\documentclass[leqno,10pt]{amsart}
\usepackage{amsfonts,amsmath,amsthm,amssymb}
\usepackage[all]{xy}
\usepackage[
colorlinks=true, linkcolor=blue, citecolor=blue]{hyperref}

\numberwithin{equation}{section}

\begin{document}

\newtheorem{theorem}{Theorem}[section]
\newtheorem{lemma}[theorem]{Lemma}
\newtheorem{proposition}[theorem]{Proposition}
\newtheorem{corollary}[theorem]{Corollary}
\newtheorem{claim}[theorem]{Claim}
\newtheorem{conjecture}[theorem]{Conjecture}

\theoremstyle{definition}
\newtheorem{definition}[theorem]{Definition}
\newtheorem{example}[theorem]{Example}

\theoremstyle{remark}
\newtheorem{remark}[theorem]{Remark}

\newenvironment{magarray}[1]
{\renewcommand\arraystretch{#1}}
{\renewcommand\arraystretch{1}}

\newcommand{\wedgebar}{\barwedge}

\newcommand{\specif}[2]{\left\{#1\,\left|\, #2\right. \,\right\}}

\newcommand{\stirl}[2]{\genfrac{\{}{\}}{0pt}{}{#1}{#2}}
\newcommand{\dstirl}[2]{\genfrac{\{}{\}}{0pt}{0}{#1}{#2}}

\renewcommand{\bar}{\overline}
\newcommand{\de}{\partial}
\newcommand{\debar}{{\overline{\partial}}}
\newcommand{\per}{\!\cdot\!}
\newcommand{\Oh}{\mathcal{O}}
\newcommand{\sA}{\mathcal{A}}
\newcommand{\sB}{\mathcal{B}}
\newcommand{\sC}{\mathcal{C}}
\newcommand{\sF}{\mathcal{F}}
\newcommand{\sG}{\mathcal{G}}
\newcommand{\sH}{\mathcal{H}}
\newcommand{\sI}{\mathcal{I}}
\newcommand{\sL}{\mathcal{L}}
\newcommand{\sM}{\mathcal{M}}
\newcommand{\sP}{\mathcal{P}}
\newcommand{\sU}{\mathcal{U}}
\newcommand{\sV}{\mathcal{V}}
\newcommand{\sX}{\mathcal{X}}
\newcommand{\sY}{\mathcal{Y}}

\newcommand{\Aut}{\operatorname{Aut}}
\newcommand{\Mor}{\operatorname{Mor}}
\newcommand{\Hom}{\operatorname{Hom}}
\newcommand{\Span}{\operatorname{Span}}
\newcommand{\HOM}{\operatorname{\mathcal H}\!\!om}
\newcommand{\DER}{\operatorname{\mathcal D}\!er}
\newcommand{\Der}{\operatorname{Der}}
\newcommand{\Ext}{{\operatorname{Ext}}}
\newcommand{\End}{{\operatorname{End}}}
\newcommand{\END}{\operatorname{\mathcal E}\!\!nd}
\newcommand{\Image}{\operatorname{Im}}
\newcommand{\coker}{\operatorname{coker}}
\newcommand{\Diff}{\operatorname{Diff}}
\newcommand{\Coder}{\operatorname{Coder}}

\renewcommand{\Hat}[1]{\widehat{#1}}
\newcommand{\dual}{^{\vee}}
\newcommand{\desude}[2]{\dfrac{\de #1}{\de #2}}

\newcommand{\A}{\mathbb{A}}
\newcommand{\N}{\mathbb{N}}
\newcommand{\R}{\mathbb{R}}
\newcommand{\C}{\mathbb{C}}
\newcommand{\Z}{\mathbb{Z}}
\renewcommand{\H}{\mathbb{H}}
\newcommand{\Q}{\mathbb{Q}}
\newcommand{\proj}{\mathbb{P}}
\newcommand{\K}{\mathbb{K}}

\newcommand{\contr}{{\mspace{1mu}\lrcorner\mspace{1.5mu}}}

\newcommand{\MC}{\operatorname{MC}}
\newcommand{\NR}{\operatorname{NR}}

\newcommand{\cD}{\mathcal{D}}
\newcommand{\cS}{\mathcal{S}}
\newcommand{\cX}{\mathcal{X}}
\newcommand{\cY}{\mathcal{Y}}
\newcommand{\cL}{\mathcal{L}}
\newcommand{\dd}{\partial}
\newcommand{\hc}[2]{\pi_{#1}\!\left(#2\right)}

\title{Two ordered formulas for higher antibrackets}

\author{Haobo Ma}
\address{H.M.: ChronoAI Pte Ltd, Singapore.}
\author{Marco Manetti}
\address{M.M.: Sapienza Universit\`a di Roma, Italy.}
\email{manetti@mat.uniroma1.it}

\author{Giulia Ricciardi}
\address{G.R.: Universit\`a degli studi di Napoli Federico II, Italy.}
\email{giulia.ricciardi2@unina.it}

\author{Wenlin Zhang}
\address{W.Z.: National University of Singapore; ChronoAI Pte Ltd, Singapore. }
\email{e1327962@u.nus.edu}

\begin{abstract}
We give closed rational formulas, in terms of the Nijenhuis--Richardson bracket, for the higher antibrackets of a linear
operator on a graded commutative algebra over a field of characteristic zero.
The first formula proves the coefficient conjecture of Manetti and Ricciardi
for iterated Nijenhuis--Richardson commutators with multiplication. The
second gives the coefficients in the reversed ordering, where the terminal
coefficient vanishes in every weight $\ge 3$. Consequently, every
antibracket of arity at least four belongs to the Lie module generated by
the binary antibracket; the ternary bracket is exceptional. More generally, for arities $n<m$ we prove that
the antibracket of arity $m$ admits a universal expression in the Lie
module generated by the antibracket of arity $n$ if and only if $n=1$, or
$m\ge n+2$ and $(n,m)\ne(5,7)$. We also explain the classical coalgebra
interpretation of the hierarchy and its homotopy-Lie and BV consequences.
We give self-contained polynomial proofs of all formulas, a determinant proof of
the universal ordered-basis property, and the corresponding low-arity
generation obstructions.
\end{abstract}


\maketitle

\section{Introduction}
\label{sec.overview}

 Given a graded commutative algebra 
$A=\bigoplus_{i\in \Z} A^{i}$ over a field of characteristic 0 and a linear operator  $f\colon A\to A$, the hierarchy of higher antibrackets of $f$,  also called Koszul brackets, is the sequence of operators 
$\Phi_f^n\colon A^{\odot n}\to A$, $n>0$, defined  by the formulas \cite{koszul85,MR,markl2}:
\begin{equation}\label{equ.defiKoszul} 
\begin{split}
\Phi^1_f(a)=\;&f(a),\\
\Phi^2_f(a,b)=\;&f(ab)-f(a)b-(-1)^{|a||b|}f(b)a,\\
\Phi^3_f(a,b,c)=\;&
f(abc)-f(ab)c-(-1)^{|a|(|b|+|c|)}f(bc)a-(-1)^{|b||c|}f(ac)b\\
&+f(a)bc+(-1)^{|a||b|}f(b)ac+(-1)^{|c|(|a|+|b|)}
f(c)ab\,,\\
\vdots\;\;&\\
\Phi^n_f(a_1,\ldots,a_n)=\;&
\sum_{k=1}^n(-1)^{n-k}\sum_{\sigma\in S(k,n-k)}\epsilon(\sigma)\; 
f(a_{\sigma(1)}\cdots a_{\sigma(k)})a_{\sigma(k+1)}\cdots a_{\sigma(n)}\,,
\end{split}\end{equation}
where: $A^{\odot n}$ is the symmetric $n$th power of $A$; 
$|a|\in \Z$ is  the degree  of a non-zero homogeneous element $a\in A$; 
$S(k,n-k)$ is the set of shuffles of type $(k,n-k)$;   
$\epsilon(\sigma)$ is the Koszul sign. Notice that the above construction is $A$-linear: for every $a\in A$ we have $\Phi^n_{af}=a\Phi^n_{f}$.

When $A$ has a unit $1\in A^0$, it is well known, and in any case easy to prove, that $\Phi^{n+1}_f=0$  
if and only if $f(1)=0$ and $f$ is a differential operator of order $\le n$ \cite{koszul85}.

We refer to \cite{akman,BDA,kravchenko2000,MR} and references therein for more properties of  higher antibrackets and for their relation with Batalin--Vilkovisky algebras, both classical and infinity-commutative.
\medskip

Together with formulas \eqref{equ.defiKoszul} there are several  recursive 
definitions of higher antibrackets. The first (see \cite[Eq. (7)]{akman}) is:
\begin{equation}\label{equ.defiakman}\begin{split} 
\Phi^1_f(a)&=f(a),\\
\Phi^{n+1}_f(a_1,\ldots,b,c)&=
\Phi^{n}_f(a_1,\ldots,bc)-\Phi^{n}_f(a_1,\ldots,b)c-(-1)^{|b||c|}\Phi^{n}_f(a_1,\ldots,c)b.
\end{split}\end{equation} 
 
Every $\Phi^n_f$ is an element of the graded Lie algebra  
$\NR(A):=(\Hom^*(\oplus_{n>0}A^{\odot n},A),[-,-]_{\NR})$, where $[-,-]_{\NR}$ is the 
Nijenhuis--Richardson bracket (see Section~\ref{sec.NR} below). 
In \cite{MR}, the second and third authors proved that 
every $\Phi^n_f$ belongs to the graded Lie subalgebra generated by $f$ and by the two multiplication maps 
\[\begin{split}
\mu_1&\colon A^{\odot 2}\to A,\qquad \mu_1(a,b)=ab,\\
\mu_2&\colon A^{\odot 3}\to A,\qquad \mu_2(a,b,c)=abc.\end{split}\]
More precisely, if $L(A)\subset \NR(A)$ denotes the graded Lie subalgebra generated by 
$\mu_1$ and $\mu_2$, then the $\K$-vector space $L(A)$ is spanned  by the sequence of operators of degree $0$
\[ \mu_n\colon A^{\odot(n+1)}\to A,\qquad \mu_n(a_0,\ldots,a_n)=a_0\cdots a_n\,,\quad n\ge 1,\]
since for every $n,m\ge 1$ we have, see \eqref{equ.bracketmuenne}:
\[[\mu_n,\mu_m]_{\NR}=(n-m)\dfrac{(n+m+1)!}{(n+1)!(m+1)!}
\mu_{n+m}.\]

Then, as proved in \cite[Cor. 2.2]{MR}, a  recursive definition, of Lie type, of higher antibrackets is: 
\begin{equation}\label{equ.ricorsivemu}
\Phi^1_f=f,\qquad \Phi^{n+1}_f=\frac{1}{n}\sum_{h=1}^n(-1)^{h}\left[\mu_h,\Phi^{n-h+1}_f\right]_{\NR},\qquad n\ge 1.
\end{equation}
In particular, every $\Phi^n_f$ belongs to the $L(A)$-submodule of $\NR(A)$ generated by $f$, where the module structure is given by the adjoint action.

Denoting by 
\[ \rho_n\colon \NR(A)\to \NR(A),\qquad \rho_n(\omega)=[\mu_n,\omega]_{\NR},\quad n\ge 1,\]
the adjoint operators, it is not difficult to prove that:
\begin{equation}\label{equ.primicasi}
\begin{split}
\Phi^2_f&=-\rho_1(f),\qquad 
\Phi^3_f=\dfrac{1}{2}(\rho_1^2+\rho_2)(f),\\[5pt]
\Phi^4_f&=-\dfrac{1}{6}(\rho_1^3+3\rho_1\rho_2+6\rho_3)f,\\[5pt]
\Phi^5_f&=\left(\dfrac{1}{30}\rho_1^4+\dfrac{1}{5}\rho_1^2\rho_2+\rho_1\rho_3+3\rho_4\right)f.
\end{split}
\end{equation}

It is proved in \cite{MR} (see Section~\ref{sec.combi}) that, for every $n\ge 1$, the antibracket $\Phi^{n+1}_f$ is a universal linear combination 
with rational coefficients of the $n$ operators
\[ \rho_1^n(f),\quad\rho_1^{n-2}\rho_2(f),\quad\rho_1^{n-3}\rho_3(f),\quad\ldots,\quad\rho_n(f).\]
Here universal means that the coefficients do not depend on the algebra $A$ and the operator $f$.

The first goal of this paper is to determine a closed formula for these coefficients, which confirms the validity of Conjecture~2.4 of \cite{MR}, cf. \cite{oeis}.

\begin{theorem}\label{thm.main1} 
For every integer $n\ge 3$ we have
\[ \Phi^{n+1}_f=\frac{(-1)^n}{(n-2)!\,(n+1)!}\sum_{i=1}^n
\frac{(n+i-2)!}{(n-i)!}\,(2\rho_1)^{n-i}\rho_i(f).\]
\end{theorem}

\begin{remark}
In the ordered family
$\rho_1^n,\rho_1^{n-2}\rho_2,\ldots,\rho_n$, all coefficients have
sign $(-1)^n$ and are nonzero. The initial cases $n=1,2$ are given in
\eqref{equ.primicasi}; the displayed factorial formula starts at $n=3$.
In particular the first two cases
covered by the theorem, $n=3,4$, give the coefficient rows
\[
(-1/6,-1/2,-1),\qquad (1/30,1/5,1,3),
\]
as in \eqref{equ.primicasi}. 
\end{remark}

The second result of this paper tells us what happens when we write $\Phi^{n+1}_f$
as a linear combination of the reversed ordered family
\[
\rho_1^n(f),\quad\rho_2\rho_1^{n-2}(f),\quad
\rho_3\rho_1^{n-3}(f),\ldots,\quad\rho_n(f).
\]

\begin{theorem}\label{thm.main2} 
For every integer $n\ge 3$ we have
\[ \Phi^{n+1}_f=\frac{(-1)^n}{(n-2)(n+1)}\sum_{i=1}^{n-1}
d^n_i\rho_i(2\rho_1)^{n-i}(f),\]
where
\[
d^n_1=\frac{1}{(n-3)!\,n!},\qquad
d^n_i=\frac{1}{(n-i-1)!\,(n-i)!}\quad 2\le i\le n-1.
\]
\end{theorem}

\begin{remark}
The coefficient of $\rho_n$ disappears in this ordering. For 
$f\colon A\to A$ and $n=3,4$
the formula reads
\[
\begin{split}
\Phi_f^4&=-\frac16\rho_1^3(f)-\frac12\rho_2\rho_1(f),\\
\Phi_f^5&=\frac1{30}\rho_1^4(f)+\frac15\rho_2\rho_1^2(f)
+\frac15\rho_3\rho_1(f).
\end{split}
\]
Every term now has a rightmost factor $\rho_1(f)=-\Phi_f^2$.
Thus the formula gives binary generation from arity four on.
Although Theorems~\ref{thm.main1} and \ref{thm.main2} can be derived from each other by repeated applications of the identities $2[\rho_n,\rho_1]=(n-1)(n+2)\rho_{n+1}$, we shall give here independent proofs, sharing the same universal model introduced in Section~\ref{sec.polymodel}. 
\end{remark}

The recursive formulas \eqref{equ.defiakman} imply that if $\Phi^n_f=0$ then $\Phi^m_f=0$ for every $m\ge n$, and Theorem~\ref{thm.main2} implies in particular that 
$\Phi^m_f$ belongs to the $L(A)$-submodule generated by $\Phi^2_f$ for every $m\ge 4$. 
It is therefore natural to ask for which pairs $(n,m)$ the antibracket $\Phi^m_f$ belongs to the $L(A)$-submodule generated by $\Phi^n_f$, independently of $A$ and $f$. 
\medskip

We say
that $\Phi^m_f$ is \emph{universally Lie generated} by $\Phi^n_f$ if there
exists a noncommutative polynomial $P_{n,m}\in \Q\langle x_1,x_2,\ldots\rangle$ such that $\Phi^m_f=P_{n,m}(\rho_1,\rho_2,\ldots)\Phi^n_f$ for every
graded commutative algebra $A$ and every linear operator $f\colon A\to A$.
Our third result gives the complete answer to the question above.

\begin{theorem}\label{thm.main3}
Let $1\le n<m$ be integers. Then $\Phi^m_f$ is universally Lie generated by
$\Phi^n_f$ if and only if
\[
n=1\qquad\text{or}\qquad m\ge n+2\ \text{ and }\ (n,m)\ne(5,7).
\]
\end{theorem}

A proof of Theorem~\ref{thm.main3} will be given in Subsection~\ref{subsec.main3}; 
it is worth mentioning here that the ``if'' part  is an almost immediate consequence of the set of identities described in the following lemma, which we consider of independent interest.

\begin{lemma}\label{lem.gap} 
For every graded commutative algebra $A$ and every linear operator $f\colon A\to A$ we have: 
\begin{align}
\bigl((2n-1)\rho_2+\rho_1^2\bigr)\Phi^n_f
&=\frac{n(n+1)(n+2)(5-n)}{12}\,\Phi^{n+2}_f,\label{equ.lemgap2}\\[4pt]
\bigl(3n(n+1)\rho_3+3n\,\rho_1\rho_2+\rho_1^3\bigr)\Phi^n_f
&=-\frac{n(n+1)(n+2)(n+3)}{4}\,\Phi^{n+3}_f,\label{equ.lemgap3}\\[4pt]
\bigl(2(n+3)\rho_4+2\rho_1\rho_3-\rho_2^2\bigr)\Phi^n_f
&=\frac{n(n+1)(n+2)(n+3)(n+4)(7-n)}{360}\,\Phi^{n+4}_f,\label{equ.lemgap4}
\end{align}
for every integer $n\ge1$. 
\end{lemma}

\begin{remark}
In particular, every antibracket universally Lie generates all the
antibrackets whose arity exceeds its own by at least three; a gap one is
possible only for $n=1$, and at gap two the pair $(5,7)$ is the unique
exception. The exception is explained by the universal relation
\begin{equation}\label{equ.caso5-7}
(\rho_1^2+9\rho_2)\Phi^5_f=0,\end{equation}
 which makes the weight-two part of the
module generated by $\Phi^5_f$ one-dimensional in the universal model. All the negative
statements are witnessed by a single pair $(A,f)$, namely the algebra $A=\K[z]$ and the
projection $f$ onto the constants.
Adjoining $\mu_0=\mathrm{Id}$ to $L(A)$ does not change the classification:
its adjoint action on an operation of arity $r$ is multiplication by $1-r$,
so inserting this action into any word adds no new span.

For a particular $A$ and $f$, the $L(A)$ submodule generated by $\Phi^n_f$ may of
course contain more $\Phi^m_f$ than the universal expressions, for instance
trivially when $\Phi^m_f=0$. Proposition~\ref{prop.unital} shows that
when $A$ is unital and $f(1)=0$ this trivial case is the only one at the
pairs excluded by Theorem~\ref{thm.main3}.
\end{remark}

\section{A combinatorial identity}
\label{sec.combi}

In \cite[Thm. 2.3]{MR}, the authors proved that 
for every positive integer $n$ there exists 
a unique sequence
$c_1^n,\ldots,c_n^n$ of rational numbers 
such that, for every graded commutative algebra $A$ and every
linear operator $f\colon A\to A$, we have
\begin{equation}\label{equ.pluto}
\Phi^{n+1}_f=(c_1^n\rho_1^n+c^n_2\rho_1^{n-2}\rho_2+c^n_3\rho_1^{n-3}\rho_3+\cdots+c^n_n\rho_n)f.\end{equation}
After Theorem~\ref{thm.main1} we know that 
\[ c_i^n=
\frac{(-1)^n2^{n-i}(n+i-2)!}{(n-2)!\,(n+1)!\,(n-i)!}\]
for every $n\ge 3$ and every $1\le i\le n$.
In \cite[Conj. 2.4]{MR}, the authors conjectured that the coefficients in  \eqref{equ.pluto} are equal to
\begin{equation}\label{equ.congettura}
c_i^n=\frac{\displaystyle (-1)^{n}\; \prod_{j=2}^{i}\dfrac{\;n(n-1)-(j-1)(j-2)\;}{2}}
{\;\displaystyle \sum_{h=2}^n h\left(\prod_{j=2}^{h}\dfrac{\;n(n-1)-(j-1)(j-2)\;}{2}\right)\left(\prod_{j=h}^{n-1}\dfrac{(1-j)(j+2)}{2}\right)}\,
\end{equation}
for every $n\ge 2$ and every $1\le i\le n$, where every  empty product is intended to be equal to $1$. The validity of this conjecture for $n=2$ follows immediately from 
\eqref{equ.primicasi}.

After the  cancellation of the common factors $(-1)^n$ and $2^{n-i}$, in order to show that Theorem~\ref{thm.main1} implies \eqref{equ.congettura}, we need to prove that, for every $n\ge 3$ and every $1\le i\le n$, we have 
\begin{equation}\label{equ.topolino}
\frac{\displaystyle \prod_{j=2}^{i}(n(n-1)-(j-1)(j-2))}
{\displaystyle \sum_{h=2}^n h\!\left(\prod_{j=2}^{h}(n(n-1)-(j-1)(j-2))\!\right)\!\left(\prod_{j=h}^{n-1}(1-j)(j+2)\right)\!}=\frac{(n+i-2)!}{(n-2)!(n+1)!(n-i)!}.
\end{equation}

Before proving \eqref{equ.topolino} it is useful to fix some notation. $\N$ is the set of nonnegative integers, so $0\in \N$.
Every binomial coefficient is intended in the extended version
\[ \binom{n}{p}=\frac{1}{p!}\prod_{i=0}^{p-1}(n-i),\qquad n\in \Z,\; p\in \N,\]
and we have the following well known identities in the ring $\Q[[x]]$ of formal power series:
\begin{equation} (1+x)^n=\sum_{p=0}^{\infty}\binom{n}{p}x^p,\qquad n\in \Z,\end{equation}
\begin{equation}
\frac{1}{(1-x)^{k+1}}=\sum_{p=0}^{\infty}\binom{k+p}{p}x^p,\qquad k\in\N.\end{equation}

We denote by 
\[ \Delta\colon \Q[x]\to \Q[x],\quad (\Delta p)(x)=p(x+1)-p(x),\]
the operator of forward difference. If $p\in \Q[x]$ has positive degree $d$ and leading coefficient $a$, then $\Delta p$ has degree $d-1$ and leading coefficient $ad$.
The powers of $\Delta$ can be computed by the formula
\[ (\Delta^m p)(x)=\sum_{k=0}^m(-1)^{m-k}\binom{m}{k}p(x+k),\qquad m\ge 1.\]

\noindent\emph{Proof of \eqref{equ.topolino}.} Let $n\ge 3$ be a fixed integer and denote, for every $1\le i\le n$, $2\le h\le n$, by 
\[P(i)=\prod_{j=2}^{i}(n(n-1)-(j-1)(j-2)),\qquad
Q(h)=\prod_{j=h}^{n-1}(1-j)(j+2),
\]
with the usual convention that an empty product equals $1$. In particular, $P(1)=1$ and $Q(n)=1$. 
Setting $S=\sum_{h=2}^n h P(h)Q(h)$, the left side of \eqref{equ.topolino} is equal to 
$P(i)/S$ and therefore it is sufficient to prove separately the following equalities:

\begin{equation}\label{equ.paperino}
P(i)=\frac{(n+i-2)!}{(n-i)!},\qquad 1\le i\le n;
\end{equation}

\begin{equation}\label{equ.paperone}
S=(n-2)!\,(n+1)!.
\end{equation}

\noindent\emph{Proof of \eqref{equ.paperino}.}
For $i=1$ it is clear. For $i\ge 2$, since
\[ n(n-1)-(j-1)(j-2)=(n-j+1)(n+j-2),\]
we have
\[\begin{split}
P(i)&=\prod_{j=2}^{i}(n-j+1)\;\prod_{j=2}^{i}(n+j-2)=
\prod_{h=1}^{i-1}(n-h)\;\prod_{h=0}^{i-2}(n+h)
=\frac{(n+i-2)!}{(n-i)!}.\end{split}
\]

\noindent\emph{Proof of \eqref{equ.paperone}.}
For every  $2\le h\le n$ we have
\[
Q(h)=(-1)^{n-h}\frac{(n-2)!\,(n+1)!}{(h-2)!\,(h+1)!}.
\]
This is immediate for $h=n$, while  for $h<n$ we have
\[\begin{split} 
Q(h)&=\prod_{j=h}^{n-1}(1-j)(j+2)=(-1)^{n-h}\prod_{j=h}^{n-1}(j-1)\;\prod_{j=h}^{n-1}(j+2)\\
&=(-1)^{n-h}\frac{(n-2)!}{(h-2)!}\cdot\frac{(n+1)!}{(h+1)!}.\end{split}\]

Thus, for every $2\le h\le n$ we have 
\[\begin{split} hP(h)Q(h)&=h\frac{(n+h-2)!}{(n-h)!}\cdot (-1)^{n-h}\frac{(n-2)!\,(n+1)!}{(h-2)!\,(h+1)!}\\[5pt]
&=(n-2)!\,(n+1)!\cdot
(-1)^{n-h}\,\frac{h\,(n+h-2)!}{(n-h)!\,(h-2)!\,(h+1)!}.\end{split}\]
Therefore we can write
\[ S=\sum_{h=2}^n hP(h)Q(h)=(n-2)!\,(n+1)!\,T,\]
where 
\[T=\sum_{h=2}^n(-1)^{n-h}\,\frac{h\,(n+h-2)!}{(n-h)!\,(h-2)!\,(h+1)!},\]
and, in order to conclude the proof of \eqref{equ.paperone}, we only need to prove that $T=1$. 

Replacing $h$ with $k+2$ and $n=m+2$ we get 
\[T=\sum_{k=0}^m(-1)^{m-k}\frac{(k+2)(m+k+2)!}{(m-k)!\,k!\,(k+3)!}=
\sum_{k=0}^m(-1)^{m-k}\binom{m}{k}\binom{m+k+2}{m}\frac{k+2}{k+3}.
\]
Recalling that $m=n-2\ge 1$ is fixed, introducing the 
polynomial 
\[q(x)=\frac{1}{m!}(x+2)\prod_{j=4}^{m+2}(x+j)\in \Q[x],\]
for every non negative integer $k$ we have
\[q(k)=\binom{m+k+2}{m}\frac{k+2}{k+3}\]
and then 
\[ T=\sum_{k=0}^m(-1)^{m-k}\binom{m}{k}q(k)=(\Delta^mq)(0).\]
On the other side,  $q(x)$ has  degree $m$ and leading coefficient $1/m!$. Hence $\Delta^mq$ is the constant polynomial $1$ and 
$T=(\Delta^mq)(0)=1$. This concludes the proof of \eqref{equ.topolino}.

\begin{remark} According to Theorem~\ref{thm.main1}, a closed formula for the coefficients in Table~1 of \cite{MR} is 
\[
x^n_i=(-1)^nn!\,c^n_i=\frac{2^{n-i}\,n!\,(n+i-2)!}{(n-2)!\,(n+1)!\,(n-i)!},\qquad n\ge3,\ 1\le i\le n.
\]
In particular, the integer sequence $x^n_n:=(-1)^nn! c_n^n$ of \cite{oeis} admits the closed expression $x^1_1=x_2^2=1$ and 
$x^n_n=\frac{(2n-2)!}{(n+1)(n-2)!}$ for every $n\ge 3$.
\end{remark}

\section{A brief review of the Nijenhuis--Richardson bracket}
\label{sec.NR}

Unless otherwise specified every vector space, symmetric product, linear map etc. is considered over a base field $\K$ of characteristic 0. 
Given a graded vector space $V$,   we denote by 
$V^{\odot n}$ its symmetric powers and by  
$\NR_{n}(V)=\Hom^*(V^{\odot(n+1)},V)$ the graded vector space of graded symmetric operators of arity $n+1$, which corresponds naturally to multilinear  maps on $n+1$ variables
\[ f\colon \underbrace{V\times\cdots\times V}_{n+1}\to V.\]
Recall that graded symmetry means that 
\[ f(v_0,\ldots,v_i,v_{i+1},\ldots,v_n)=(-1)^{|v_i||v_{i+1}|}f(v_0,\ldots,v_{i+1},v_{i},\ldots,v_n),\]
where $|v|$ denotes the  degree  
of a homogeneous vector $v\in V$. 

Given homogeneous $f\in \NR_n(V)$ and $g\in \NR_m(V)$, $n,m\ge 0$,
their Nijenhuis--Richardson bracket (see \cite{LMDT,NijRich67}) is defined as

\[ [f,g]_{\NR}=f\wedgebar g-(-1)^{|f||g|}g\wedgebar f \in \NR_{n+m}(V),\]
where
\[ f\wedgebar g
(v_{0},\ldots, v_{n+m})=\!\!\!
\sum_{\sigma\in S(m+1,n)}\epsilon(\sigma)
f(g(v_{\sigma(0)},\ldots, v_{\sigma(m)}), v_{\sigma(m+1)},\ldots, 
v_{\sigma(m+n)}),\]
and $S(m+1,n)$ is the set of shuffles of type $(m+1,n)$, i.e., the set of permutations $\sigma$ of $0,\ldots,n+m$ 
such that $\sigma(0)<\cdots<\sigma(m)$ and $\sigma(m+1)<\cdots<\sigma(m+n)$. The Koszul sign 
$\epsilon(\sigma)$ is equal to $(-1)^{\alpha}$, where $\alpha$ is the number of pairs $(i,j)$ such that
$i<j$, $\sigma(i)>\sigma(j)$ and the two vectors $v_{\sigma(i)},v_{\sigma(j)}$ have odd degree.

Observe that when $f\in \NR_0(V)$ the product 
$f\wedgebar g$ is the same as the composition product $f\circ g$ and therefore 
the Nijenhuis--Richardson bracket reduces to the usual graded commutator on $\NR_0(V)$.
We  denote by $\NR(V)=\prod_{n\ge 0}\NR_n(V)$;
the Nijenhuis--Richardson bracket induces
 on $\NR(V)$ a structure of 
graded Lie algebra:
\[ \left[\sum_{i=0}^{\infty}f_i\,,\sum_{j= 0}^{\infty}g_j\right]_{\NR}=\sum_{n= 0}^{\infty}\;\; \sum_{i=0}^n [f_i,g_{n-i}]_{\NR},\qquad f_i,g_i\in \NR_i(V).\]
If $S^c(V)=\bigoplus_{n>0}V^{\odot n}$ is the reduced symmetric coalgebra generated by 
$V$, see e.g. \cite[Chapter 11]{LMDT}, then the composition on the left with the canonical projection $\pi\colon S^c(V)\to V$ gives an isomorphism of graded vector spaces 
\[ \pi_*\colon \Coder^*(S^c(V),S^c(V))\to \Hom^*(S^c(V),V)=\NR(V),\]
and the Nijenhuis--Richardson bracket corresponds, via $\pi_*$ to the graded commutator.

Assume now that $A$ is a graded commutative algebra over a field of characteristic 0, then there exists a distinguished sequence 
$\mu_n\in \NR_n(A)$, $n\ge 0$, corresponding to multiplication in $A$:
\[ \mu_n(a_0,\ldots,a_n)=a_0a_1\cdots a_n.\] 

For every $n,m\ge 0$ we have 
\begin{equation}\label{equ.bracketmuenne} 
\mu_n\wedgebar \mu_m=\dbinom{n+m+1}{m+1}\mu_{n+m},\qquad 
[\mu_n,\mu_m]_{\NR}=(n-m)\dfrac{(n+m+1)!}{(n+1)!(m+1)!}
\mu_{n+m}.\end{equation}
In fact,  the binomial coefficient in the first formula is equal to  the cardinality of the set of shuffles involved in the formula for the product $\wedgebar$.

Since the coefficients in \eqref{equ.bracketmuenne} are rational numbers independent of $A$, we obtain that the $\Q$-vector space $\NR(A)$ is a module over the Lie algebra $\mathfrak{g}$ defined below.

\begin{definition} We denote by $\mathfrak{g}$  the (infinite dimensional) Lie algebra 
over $\Q$ with basis $\rho_1,\rho_2,\ldots$ and bracket
\begin{equation}\label{equ.astrattag}
[\rho_n,\rho_m]=(n-m)\dfrac{(n+m+1)!}{(n+1)!(m+1)!}\rho_{n+m}.\end{equation}
\end{definition}


In order to see that \eqref{equ.astrattag} is a Lie bracket it is sufficient to observe that if $A$ is any commutative algebra with unit, then the maps $\mu_n$ are linearly independent in $\NR(A)$ and $\mathfrak{g}$ is isomorphic to the Lie subalgebra of $\NR(A)$ spanned by $\mu_1,\mu_2,\ldots$.

In general,  the linear map
\[ \mathfrak{g}\to \NR(A),\qquad \rho_n\mapsto \mu_n,\]
is a morphism of graded Lie algebras over $\Q$ and therefore $\NR(A)$ inherits a structure of left module over the universal enveloping algebra $U(\mathfrak{g})$:
\[ U(\mathfrak{g})\times \NR(A)\rightarrow \NR(A),\quad (\rho_i,\phi)\mapsto \rho_i\phi=[\mu_i,\phi]_{\NR}.\]

For a linear operator $f\colon A\to A$, we can 
give a different description of the antibrackets $\Phi^n_f$ involving the pre-Lie product $\wedgebar$. Since 
\[\left[\mu_{n-i}\wedgebar (f\wedgebar\mu_{i-1})\right](a_1,\ldots,a_{n})=\sum_{\sigma\in S(i,n-i)}\epsilon(\sigma) 
f(a_{\sigma(1)}\cdots a_{\sigma(i)})a_{\sigma(i+1)}\cdots a_{\sigma(n)},\quad 1\le i\le n,\]
according to \eqref{equ.defiKoszul} we can write 
\begin{equation}\label{equ.defiKoszul2}
\Phi^n_f=\sum_{i=1}^n(-1)^{n-i}\mu_{n-i}\wedgebar (f\wedgebar\mu_{i-1}).
\end{equation}

\begin{remark} 
The recursive definition \eqref{equ.ricorsivemu}
\[\Phi^1_f=f,\qquad \Phi^{n+1}_f=\frac{1}{n}\sum_{h=1}^n(-1)^{h}\rho_h\left(\Phi^{n-h+1}_f\right),\qquad n\ge 1,\]
applies to every $U(\mathfrak{g})$-module $V$ and every $f\in V$. 
In this greater generality we get  
\[ \Phi^2_f=-\rho_1(f),\quad
\Phi^3_f=\dfrac{1}{2}(\rho_1^2+\rho_2)f,\quad
\Phi^4_f=-\dfrac{1}{6}(\rho_1^3+3\rho_1\rho_2+6\rho_3)f,\]
as in \eqref{equ.primicasi}, but the computation in the free $U(\mathfrak{g})$-module generated by $f$ gives
\begin{equation}\label{equ.caso5PBW}
\Phi^5_f=\left(\frac1{24}\rho_1^4+\frac14\rho_1^2\rho_2+\rho_1\rho_3+\frac{11}4\rho_4
+\frac18\rho_2^2\right)f,
\end{equation}
which differs from the value written in \eqref{equ.primicasi}.
The difference between the two expressions of $\Phi^5_f$ 
gives the polynomial identity  
\[
\left(\rho_2^2+\frac1{15}\rho_1^4+\frac25\rho_1^2\rho_2-2\rho_4\right)f=0
\]
in $\NR(A)$ for every $f\colon A\to A$.
\end{remark}

\section{The polynomial model}
\label{sec.polymodel}

For every positive integer $k$ denote by $\cD_k$  the first-order differential operator  on $\Q[[x,t]]$
\[
\cD_k=\frac{x^k}{k!}-\frac{x^{k+1}\dd_x+t^{k+1}\dd_t}{(k+1)!}.
\]
It maps homogeneous polynomials of degree $m$ to homogeneous polynomials of degree $m+k$.

\begin{lemma}\label{lem.primitivo} 
The linear map 
\[ \mathfrak{g}\to 
\Hom_{\Q}(\Q[[x,t]],\Q[[x,t]])
,\qquad \rho_n\mapsto \cD_n,\]
is a morphism of Lie algebras. Hence $\Q[[x,t]]$ is a left $U(\mathfrak{g})$-module with multiplication $\rho_i\psi=\cD_i(\psi)$, for $\psi\in \Q[[x,t]]$.
\end{lemma}

\begin{proof} 
Setting 
\[ \sP_n=(n+1)!\cD_n=(n+1)x^n-x^{n+1}\dd_x-t^{n+1}\dd_t,\]
we need to prove that $[\sP_n,\sP_m]=(n-m)\sP_{n+m}$. 
Since $\sP_n$ is continuous in the $\mathfrak{m}$-adic topology, where $\mathfrak{m}=(x,t)$ is the maximal ideal, the brackets
$[\sP_n,\sP_m]$ are uniquely determined by their values on monomials $x^at^b$.

\[ \begin{split}\sP_n\sP_m(x^at^b)&=\sP_n\left((m+1)x^{m+a}t^b-ax^{m+a}t^b-bx^at^{m+b}\right)\\
&=((n+1)(m+1)x^{m+n+a}t^b-(n+1)ax^{n+m+a}t^b-(n+1)bx^{n+a}t^{m+b})\\
&\quad-((m+a)(m+1)x^{n+m+a}t^b-a(m+a)x^{n+m+a}t^b-abx^{n+a}t^{m+b})\\
&\quad-(b(m+1)x^{m+a}t^{n+b}-abx^{m+a}t^{n+b}-b(m+b)x^at^{n+m+b})
\end{split}\]

\[ \begin{split}\sP_m\sP_n(x^at^b)&=((n+1)(m+1)x^{m+n+a}t^b-(m+1)ax^{n+m+a}t^b-
(m+1)bx^{m+a}t^{n+b})\\
&\quad-((n+a)(n+1)x^{n+m+a}t^b-a(n+a)x^{n+m+a}t^b-abx^{m+a}t^{n+b})\\
&\quad-(b(n+1)x^{n+a}t^{m+b}-abx^{n+a}t^{m+b}-b(n+b)x^at^{n+m+b})
\end{split}\]
And therefore, after some straightforward simplifications, 
\[\begin{split} 
[\sP_n,\sP_m](x^at^b)
&=(n-m)((n+m+1)x^{n+m+a}t^b-ax^{n+m+a}t^b-bx^at^{n+m+b})\\
&=(n-m)\sP_{n+m}(x^at^b).\end{split}\]
\end{proof}

It is immediate to check that $\Q[x,t]$ and $t\Q[[x,t]]$ are
$U(\mathfrak{g})$-submodules of $\Q[[x,t]]$.

\begin{lemma}\label{lem.filtrazione}
For every $n>0$ the subspace 
\[ H(n):=\{ \phi\in \Q[[x,t]]\mid (x-t)^n \text{ divides }\dd_t\phi\}\]
is an $U(\mathfrak{g})$-submodule.
\end{lemma}

\begin{proof}
Denote by $I^n\subset\Q[[x,t]]$ the principal ideal generated by $(x-t)^n$, so that 
$H(n)=\{\phi\in \Q[[x,t]]\mid \dd_t\phi\in I^n\}$. 
Since $\cD_k(I^n)\subset I^n$ for every $k,n$, and $\cD_k\de_t=\dd_t\cD_k+\frac{t^k\dd_t}{k!}$, for every $\phi\in H(n)$ we have 
\[ \dd_t\cD_k\phi=\cD_k\dd_t\phi-\frac{t^k}{k!}\dd_t\phi\in I^n.\]
\end{proof}

For later use we introduce two sequences of special elements in $t\Q[[x,t]]$:
\begin{equation}\label{equ.phiennei}
\begin{split}
\phi^{n,i}&=\frac{x^{n-i}t^i}{(n-i)!\,i!},\quad 1\le i\le n;\\
\phi^n&=\sum_{i=1}^n(-1)^{n-i}\phi^{n,i}=\frac{(t-x)^n-(-x)^n}{n!},\quad 1\le n.
\end{split}\end{equation}

For every graded commutative  $A$ and every
linear endomorphism $f\colon A\to A$, we can define a linear map 
\[ \Gamma_f\colon t\Q[[x,t]]\to \NR(A)\]
in the following way: for any 
\[ \psi=\sum_{i>0}\sum_{j\ge 0} \psi_{ij}\frac{x^j}{j!}\frac{t^{i}}{i!}\in t\Q[[x,t]]\]
define
\[
\Gamma_f(\psi)=\sum_{i>0}\sum_{j\ge 0}\psi_{ij}\;\mu_j\wedgebar (f\wedgebar\mu_{i-1}).
\]
This sum is defined arity by arity: only the finitely many pairs $i+j=N$
contribute to arity $N$. Thus $\Gamma_f$ is continuous for the total-degree
filtration and the arity filtration on $\NR(A)$.

\begin{lemma}\label{lem.pippo} 
In the above notation, the linear map 
$\Gamma_f\colon t\Q[[x,t]]\to \NR(A)$
is a morphism of $U(\mathfrak{g})$-modules such that, in the notation \eqref{equ.phiennei},  
\[\Gamma_f(t)=f,\qquad \Gamma_f(\phi^{n,i})=\mu_{n-i}\wedgebar(f\wedgebar\mu_{i-1}),\quad
\Gamma_f(\phi^n)=\Phi^n_f.\]
\end{lemma}

\begin{proof} The equality $\Gamma_f(\phi^{n,i})=\mu_{n-i}\wedgebar(f\wedgebar\mu_{i-1})$ follows directly from definition and $\Gamma_f(\phi^n)=\Phi^n_f$ follows from 
\eqref{equ.defiKoszul2}.

Since $\Gamma_f$ maps homogeneous polynomials of degree $n$ into 
$\NR_{n-1}(A)$,  it is sufficient to prove that 
\[ \Gamma_f(\cD_k\phi^{n,i})=[\mu_k,\Gamma_f(\phi^{n,i})]_{\NR}.\]

Put $T_{p,q}=\mu_q\wedgebar(f\wedgebar\mu_{p-1})$ for $p\ge1$, $q\ge0$.
Counting shuffles gives
\[
\mu_k\wedgebar T_{p,q}=\binom{q+k}{k}T_{p,q+k},\qquad
T_{p,q}\wedgebar\mu_k=\binom{q+k}{k+1}T_{p,q+k}
+\binom{p+k}{k+1}T_{p+k,q}.
\]
For the first equality, fix the $p$ arguments inside $f$ and choose the $q$
arguments outside $f$ in the inserted $T_{p,q}$ among the remaining $q+k$.
For the second equality the inserted product lies either outside $f$,
with $\binom{q+k}{k+1}$ choices, or inside $f$, with
$\binom{p+k}{k+1}$ choices. The final shuffle has the same Koszul sign,
since multiplication is even. Subtracting and using $p=i$, $q=n-i$ gives
(the identity also appears in \cite[Lemma 6.3]{MR})

\begin{equation}
[\mu_k,\Gamma_f(\phi^{n,i})]_{\NR}=\left(\binom{n-i+k}{k}-\binom{n-i+k}{k+1}\right)\Gamma_f(\phi^{n+k,i})-\binom{k+i}{k+1}\Gamma_f(\phi^{n+k,i+k}),
\end{equation}

On the other hand, a simple computation
 shows that 
\[
\cD_k(x^at^b)=\Bigl(\frac1{k!}-\frac{a}{(k+1)!}\Bigr)x^{a+k}t^b-\frac{b}{(k+1)!}\,x^at^{b+k}, 
\]
and
\begin{equation}\label{equ.Dkphini}
\cD_k(\phi^{n,i})=\left(\binom{n-i+k}{k}-\binom{n-i+k}{k+1}\right)\phi^{n+k,i}-\binom{k+i}{k+1}\phi^{n+k,i+k}.
\end{equation}
\end{proof}

The next lemma shows that for some pair $(A,f)$ the morphism $\Gamma_f$ of Lemma~\ref{lem.pippo} is injective.

\begin{lemma}\label{lem.injective}
Let $A=\K[z]$ and let $f\colon A\to A$ be a linear map such that $f(1)\ne0$ and $f(z^i)=0$ for
every $i>0$ (for instance, the projection onto the constants). Then
$\Gamma_f\colon t\Q[[x,t]]\to\NR(A)$ is injective. Consequently, for $p,q\in U(\mathfrak g)$ and
$n,m\ge1$ we have $p\,\phi^m=q\,\phi^n$ in $t\Q[[x,t]]$ if and only if $p\,\Phi^m_f=q\,\Phi^n_f$
for every graded commutative algebra $A$ and every linear operator $f\colon A\to A$.
\end{lemma}

\begin{proof}
Since $\Gamma_f$ maps the homogeneous component of degree $n$ into $\NR_{n-1}(A)$, it is enough to
show that, for every fixed $n>0$, the operations $\Gamma_f(\phi^{n,i})=\mu_{n-i}\wedgebar(f\wedgebar\mu_{i-1})$,
$1\le i\le n$, are linearly independent over $\Q$.

Consider the matrix $(a_{ij})\in M_{n,n}(A)$ 
of coefficients
\[ a_{ij}=[\mu_{n-i}\wedgebar (f\wedgebar\mu_{i-1})](\,\underbrace{1,\ldots,1}_{j},\underbrace{z,\ldots,z}_{n-j}\,)\qquad i,j=1,\ldots,n.\]
Since $f(z^i)=0$ for every $i>0$, we have $a_{ij}=0$ for $i>j$, and $a_{ii}=f(1)z^{n-i}$.
Since $A$ is a domain and $f(1)\ne0$,
the determinant is nonzero, and the claim follows.

For the last statement, Lemma~\ref{lem.pippo} gives
$\Gamma_f(p\,\phi^m-q\,\phi^n)=p\,\Phi^m_f-q\,\Phi^n_f$ for every pair $(A,f)$; the ``only if''
part follows, and the ``if'' part follows from the injectivity of $\Gamma_f$ for the pair above.
\end{proof}

\begin{remark}
Given $p(\rho_1,\rho_2,\ldots)\in U(\mathfrak{g})$, if 
$p(\rho_1,\rho_2,\ldots)t=0$ in $\Q[x,t]$, then $p(\rho_1,\rho_2,\ldots)(f)=0$ 
in $\NR(A)$ for every $A$ and every $f$; the converse is also true in view of Lemma~\ref{lem.injective}.  
Therefore, the left ideal
\[I=\{\,p(\rho_1,\rho_2,\ldots)\in U(\mathfrak{g})\mid p(\rho_1,\rho_2,\ldots)t=0\}\]
is precisely the subset of polynomial identities of antibrackets.
\end{remark}

\begin{remark} Lemma~\ref{lem.pippo} is a slight modification of \cite[Lem. 6.3]{MR}; more precisely, the morphism $\Psi\mapsto \Psi_f$ of \cite[Lem. 6.3]{MR} is, up to isomorphism, the restriction of $\Gamma_f$ to the $U(\mathfrak{g})$-submodule
\[ \mathfrak{a}=t\Q[x][[t]]=\left\{\sum_{i=1}^\infty p_i(x)t^i\mid p_i(x)\in \Q[x]\right\}.\] 
\end{remark}

\section{Proof of Theorems~\ref{thm.main1}, \ref{thm.main2} and \ref{thm.main3}}
\label{sec.proofs}

In view of Lemmas~\ref{lem.pippo} and \ref{lem.injective} it is sufficient to prove  the equivalent statements for the sequence $\phi^n=((t-x)^n-(-x)^n)/n!$  
in the $U(\mathfrak{g})$-module $t\Q[[x,t]]$.

\begin{lemma}\label{lem.paperoga}
For every $G\in \Q[[x,t]]$ we have 
\[ e^{2\cD_1}(G)(x,t)=(1+x)^2G\left(\frac{x}{1+x},\frac{t}{1+t}\right).\]
\end{lemma}

\begin{proof}

By continuity and linearity we may take $G=x^at^b$, so that

\[ (1+x)^2G\left(\frac{x}{1+x},\frac{t}{1+t}\right)=x^a(1+x)^{2-a}\,t^b(1+t)^{-b}=
\sum_{j,k\ge 0}\binom{2-a}{j}\binom{-b}{k}x^{a+j}t^{b+k}
.\]

Write
$2\cD_1=\cX+\cY$ with 
\[\cX=2x-x^2\dd_x,\text{ and }\cY=-t^2\dd_t;\] 
these operators commute, since they act on different variables. In particular
$e^{2\cD_1}=e^{\cX}e^{\cY}$.

Since 
\[\cX(x^c)=(2-c)x^{c+1},\qquad \cY(t^c)=-ct^{c+1},\]
we get 
\[
\frac{\cX^j}{j!}(x^a)=\frac{(2-a)(1-a)\cdots(3-a-j)}{j!}x^{a+j}=\binom{2-a}{j}x^{a+j},\qquad
\frac{\cY^k}{k!}(t^b)=\binom{-b}{k}t^{b+k},
\]
for every $j,k\ge 0$. Therefore 

\[ e^{2\cD_1}(x^at^b)=e^{\cX}e^{\cY}(x^at^b)=\sum_{j,k\ge 0}\binom{2-a}{j}\binom{-b}{k}x^{a+j}t^{b+k}.\]
\end{proof}

\subsection{Proof of Theorem~\ref{thm.main1}}

For every $G\in \Q[[x,t]]$ and every integer $d$ we denote by
$[G]_d$ its homogeneous component of degree $d$. 

Let $G\in \Q[[x,t]]$ be a homogeneous polynomial of degree $d$, then $\cD_1^j(G)$ is homogeneous of degree $d+j$. Therefore, according to Lemma~\ref{lem.paperoga}, we have
\begin{equation}\label{equ.compo} 
(2\cD_1)^{j}(G)(x,t)=j![e^{2\cD_1}(G)]_{d+j}=
j!\left[(1+x)^2G\left(\frac{x}{1+x},\frac{t}{1+t}\right)\right]_{d+j}.
\end{equation}

It is useful to set 
\[
X=\frac{x}{1+x},\qquad T=\frac{t}{1+t}=1-\frac{1}{1+t},
\]
so that \eqref{equ.compo} becomes
\begin{equation}\label{equ.compo2} 
(2\cD_1)^{j}(G)(x,t)=j!\left[e^{2\cD_1}(G)\right]_{d+j}=
j!\left[(1+x)^2G(X,T)\right]_{d+j}.
\end{equation}

Let $n\ge3$ be a fixed integer and denote by 
\[
a_i^n=(-1)^n\frac{(n+i-2)!}{(n-2)!\,(n+1)!\,(n-i)!},\qquad\text{ for }1\le i\le n,
\]
the coefficients in the statement of Theorem~\ref{thm.main1}. 
The polynomial 
\[\cD_i(t)=\frac{x^it}{i!}-\frac{t^{i+1}}{(i+1)!}\]
is homogeneous of degree $i+1$. By the above formula \eqref{equ.compo2} (with $j=n-i$)
\[
(2\cD_1)^{n-i}\cD_i(t)=(n-i)!\left[(1+x)^2\Bigl(\frac{X^iT}{i!}-\frac{T^{i+1}}{(i+1)!}\Bigr)\right]_{n+1}.
\]

\[ a^n_i(2\cD_1)^{n-i}\cD_i(t)=(-1)^n\frac{(n+i-2)!}{(n-2)!\,(n+1)!}
\left[(1+x)^2\left(\frac{X^iT}{i!}-\frac{T^{i+1}}{(i+1)!}\right)\right]_{n+1}.\]
Finally
\begin{equation}\label{eq:L}
\sum_{i=1}^na^n_i(2\cD_1)^{n-i}\cD_i(t)=\frac{(-1)^n}{(n-2)!\,(n+1)!}\;
\left[(1+x)^2\sum_{i\ge1}(n+i-2)!\left(\frac{X^iT}{i!}-\frac{T^{i+1}}{(i+1)!}\right)\right]_{n+1}.
\end{equation}
We have written $\sum_{i\ge 1}$ instead of $\sum_{i=1}^n$ because the summands with $i>n$ have no homogeneous components of degree $n+1$.
Using the binomial series 
\[\frac{1}{(1-z)^{k+1}}=\sum_{j\ge0}\binom{k+j}{j}z^j,\qquad k\ge 0,\]
first for $k=n-2$, $z=X$, and then for $k=n-3$, $z=T$, we get 

\[\begin{split}
\sum_{i\ge1}(n+i-2)!\frac{X^i}{i!}&=(n-2)!\sum_{i\ge1}\binom{n+i-2}{i}X^i=
(n-2)!\left(\frac{1}{(1-X)^{n-1}}-1\right)\\[7pt]
&=(n-2)!((1+x)^{n-1}-1).\\[10pt]
\sum_{i\ge1}(n+i-2)!\frac{T^{i+1}}{(i+1)!}&=\sum_{j\ge2}(n+j-3)!\frac{T^j}{j!}=
(n-3)!\sum_{j\ge2}\binom{n+j-3}{j}T^j\\[7pt]
&=(n-3)!((1+t)^{n-2}-1)-(n-2)!T.
\end{split}
\]

\[
\sum_{i\ge1}(n+i-2)!\left(\frac{X^iT}{i!}-\frac{T^{i+1}}{(i+1)!}\right)
=(n-2)!\,(1+x)^{n-1}\,T+(n-3)!(1-(1+t)^{n-2}).
\]
Since $\left[(1+x)^2(1-(1+t)^{n-2})\right]_{n+1}=0$ and $T=1-(1+t)^{-1}$,  
we have
\[\begin{split}
\sum_{i=1}^na^n_i(2\cD_1)^{n-i}\cD_i(t)&=\frac{(-1)^n}{(n-2)!\,(n+1)!}
\left[(n-2)!(1+x)^{n+1}T\right]_{n+1}\\
&=\frac{(-1)^n}{(n+1)!}\left[(1+x)^{n+1}-\frac{(1+x)^{n+1}}{1+t}\right]_{n+1}\\
&=\frac{(-1)^n}{(n+1)!}\left(x^{n+1}-\sum_{j=0}^{n+1}(-1)^{j}\binom{n+1}{j}x^{n+1-j}t^{j}\right)=\frac{(t-x)^{n+1}-(-x)^{n+1}}{(n+1)!}.\end{split}\]

Now,  Theorem~\ref{thm.main1} follows immediately from the equality
\[\begin{split}\Phi^{n+1}_f&=\Gamma_f\left(\frac{(t-x)^{n+1}-(-x)^{n+1}}{(n+1)!}
\right)\\[7pt]
&=\sum_{i=1}^na^n_i\Gamma_f((2\cD_1)^{n-i}\cD_i(t))=
\sum_{i=1}^na^n_i(2\rho_1)^{n-i}\rho_i(f).\end{split}\]
\bigskip\bigskip

\subsection{Proof of Theorem~\ref{thm.main2}}

Let $n\ge 3$ be fixed. We want to prove that 
\[ (n-2)(n+1)!\Phi^{n+1}_f=\sum_{i=1}^{n-1}
b^n_i\rho_i(2\rho_1)^{n-i}(f),\]
where
\[
b^n_1=\frac{(-1)^n }{(n-3)!},\qquad
b^n_i=\frac{(-1)^nn!}{(n-i-1)!\,(n-i)!}\quad 2\le i\le n-1.
\]
According to Lemma~\ref{lem.pippo} it is sufficient to prove the equality

\begin{equation}\label{equ.problemA}
(n-2)((t-x)^{n+1}-(-x)^{n+1})=\sum_{i=1}^{n-1} b^n_i\,\cD_i\bigl((2\cD_1)^{n-i}(t)\bigr).
\end{equation}

By Lemma~\ref{lem.paperoga} we have 
\begin{equation}\label{equ.paperina}
(2\cD_1)^p(t)=p!\left[(1+x)^2\frac{t}{1+t}\right]_{p+1}
=\begin{cases} x^2-(t-x)^2&\text{ for }p=1\\[8pt]
(-1)^p\,p!\,t^{p-1}(t-x)^2&\text{ for }p\ge 2.\end{cases}
\end{equation}
A direct computation gives
\[ b^n_{n-1}\cD_{n-1}(x^2)=(-1)^n n!\left(\frac{x^{n+1}}{(n-1)!}-\frac{2x^{n+1}}{n!}
\right)=-(n-2)(-x)^{n+1},\]
and therefore Equation~\eqref{equ.problemA} is equivalent to 
\begin{equation}\label{equ.minnie} 
\frac{b^n_1}{2}(2\cD_1)^n(t)+
\sum_{i=2}^{n-1} b^n_i\,\cD_i\left((-1)^{n-i}(n-i)! t^{n-i-1}(t-x)^2\right)=(n-2)(t-x)^{n+1}.
\end{equation}

Since
\[\frac{b^n_1}{2}(2\cD_1)^n(t)=\frac{(-1)^n }{2(n-3)!}(-1)^n\,n!\,t^{n-1}(t-x)^2=(n-2)\binom{n}{2}t^{n-1}(t-x)^2,\]
the Equation~\eqref{equ.minnie} is equivalent to 

\begin{equation}\label{equ.minnie2} 
\sum_{i=2}^{n-1} b^n_i\,\cD_i\left((-1)^{n-i}(n-i)! t^{n-i-1}(t-x)^2\right)=(n-2)\left((t-x)^{n+1}-\binom{n}{2}t^{n-1}(t-x)^2\right).
\end{equation}

Another direct computation gives, for $m\ge0$ and $i\ge1$,
\[\cD_i\bigl(t^m(t-x)^2\bigr)=t^m(t-x)\frac{B_{m,i}(x,t)}{(i+1)!}\]
where $B_{m,i}$ is the homogeneous polynomial of degree $i+1$
\[ B_{m,i}(x,t)=(i+1)x^it-(i-1)x^{i+1}+m\,xt^i-(m+2)t^{i+1}.\]
In particular, for every $2\le i\le n-1$ we have
\[ b^n_i\cD_i((-1)^{n-i}(n-i)! t^{n-i-1}(t-x)^2)=(-1)^i\binom{n}{i+1}t^{n-i-1}(t-x)B_{n-i-1,i}(x,t).\]
Replacing this expression in \eqref{equ.minnie2} and dividing by $t-x$ we get

\begin{equation}\label{equ.minnie3} 
\sum_{i=2}^{n-1} (-1)^i\binom{n}{i+1}t^{n-i-1}B_{n-i-1,i}(x,t)=(n-2)\left((t-x)^{n}-\binom{n}{2}t^{n-1}(t-x)\right).
\end{equation}

Since all summands on both sides
 of \eqref{equ.minnie3} are homogeneous polynomials of the same degree, we can check its validity in case $t=1$, i.e., passing to 
their dehomogenizations. Setting $j=i+1$ we get

\begin{equation}\label{equ.minnie4} 
-\sum_{j=3}^{n} (-1)^{j}\binom{n}{j}B_{n-j,j-1}(x,1)=(n-2)\left((1-x)^{n}-\binom{n}{2}(1-x)\right).
\end{equation}
Since $B_{n-j,j-1}(x,1)=jx^{j-1}-(j-2)x^j+(n-j)x-(n-j+2)$, 
we can write the left side of
Equation~\eqref{equ.minnie4} as $A_1-A_2+C_1-C_2$, where 
\begin{align*}
A_1&=\sum_{j=0}^2(-1)^{j}\binom{n}{j}(jx^{j-1}-(j-2)x^j),\quad &&A_2=\sum_{j=0}^n(-1)^{j}\binom{n}{j}(jx^{j-1}-(j-2)x^j),\\[7pt]
C_1&=\sum_{j=0}^2(-1)^{j}\binom{n}{j}((n-j)x-(n-j+2)),\quad &&C_2=\sum_{j=0}^n(-1)^{j}\binom{n}{j}((n-j)x-(n-j+2)).\end{align*}
A direct computation gives
\[  A_1=(n-2)nx-(n-2),\qquad
C_1=-(n-2)nx+(n-2)-(n-2)\binom{n}{2}(1-x).\]
Applying the differential operator $F=(x-1)\partial_x-2$ to  
\[ (1-x)^n=\sum_{j=0}^n(-1)^j\binom{n}{j}x^j\]
we get 
\[ (n-2)(1-x)^{n}=\sum_{j=0}^n(-1)^j\binom{n}{j}((j-2)x^{j}-jx^{j-1})=-A_2.\]
Evaluating the derivative at $x=1$ of $x^k(x-1)^n$, $k\ge 0$, we get 
\[ \sum_{j=0}^n(-1)^j\binom{n}{j}(n-j+k)=0\]
and then $C_2=0$.
Thus, 
\[ A_1-A_2+C_1-C_2=(n-2)\left((1-x)^{n}-\binom{n}{2}(1-x)\right)\]
and this concludes the proof of Theorem~\ref{thm.main2}.

\subsection{Proof of  Lemma~\ref{lem.gap} and Theorem~\ref{thm.main3}}
\label{subsec.main3}

According to Lemma~\ref{lem.pippo}, the proof of Lemma~\ref{lem.gap} is a direct consequence of the following three sequences of algebraic equalities in the $U(\mathfrak{g})$-module $t\Q[[x,t]]$:  
\begin{align}
\bigl((2n-1)\cD_2+\cD_1^2\bigr)\phi^n
&=\frac{n(n+1)(n+2)(5-n)}{12}\,\phi^{n+2},\label{equ.gap2}\\[3pt]
\bigl(3n(n+1)\cD_3+3n\,\cD_1\cD_2+\cD_1^3\bigr)\phi^n
&=-\frac{n(n+1)(n+2)(n+3)}{4}\,\phi^{n+3},\label{equ.gap3}\\[3pt]
\bigl(2(n+3)\cD_4+2\cD_1\cD_3-\cD_2^2\bigr)\phi^n
&=\frac{n(n+1)(n+2)(n+3)(n+4)(7-n)}{360}\,\phi^{n+4},\label{equ.gap4}
\end{align}
where, as above, 
\[
\cD_k=\frac{x^k}{k!}-\frac{x^{k+1}\dd_x+t^{k+1}\dd_t}{(k+1)!},\qquad
\phi^n=\frac{(t-x)^n-(-x)^n}{n!},\quad k,n\ge 1.
\]

For every $k\ge 1$
consider the differential operator on $\Q[[x,t]]$: 
\[
\widetilde{\cD}_k=\cD_k-\frac{t^k}{k!}
=\frac{x^k-t^k}{k!}-\frac{x^{k+1}\dd_x+t^{k+1}\dd_t}{(k+1)!}.
\]
We have already seen in the proof of Lemma~\ref{lem.filtrazione} that 
$\dd_t\cD_k=\widetilde{\cD}_k\dd_t$. Set $u=t-x$; then 
$\dd_t\colon  t\Q[[x,t]]\to \Q[[x,t]]=\Q[[x,u]]$ is a linear isomorphism and $\dd_t\phi^n=(t-x)^{n-1}/(n-1)!=u^{n-1}/(n-1)!$; setting $a=n-1$ and applying $a!\dd_t$,   the three equalities \eqref{equ.gap2}, \eqref{equ.gap3} and \eqref{equ.gap4}  become respectively: 
\begin{equation}\label{equ.threeequalities1}
\begin{split}
\bigl((2a+1)\widetilde{\cD}_2+\widetilde{\cD}_1^2\bigr)u^a
&=\frac{(a+3)(4-a)}{12}\,u^{a+2},\\[4pt]
\bigl(3(a+1)(a+2)\widetilde{\cD}_3+3(a+1)\widetilde{\cD}_1\widetilde{\cD}_2
+\widetilde{\cD}_1^3\bigr)u^a&=-\frac{a+4}{4}\,u^{a+3},\\[4pt]
\bigl(2(a+4)\widetilde{\cD}_4+2\widetilde{\cD}_1\widetilde{\cD}_3
-\widetilde{\cD}_2^2\bigr)u^a&=\frac{(6-a)(a+5)}{360}\,u^{a+4}.
\end{split}
\end{equation}

For all integers $k\ge1$ and $b,c\ge0$ we have
\begin{equation}\label{equ.action}
\widetilde{\cD}_k(x^bu^c)=-\frac{1}{(k+1)!}\left((b+(k+1)c)\,x^{b+k}u^c
+\sum_{j=1}^k\binom{k+1}{j+1}(c+j+1)\,x^{b+k-j}u^{c+j}\right).
\end{equation}
In fact, denoting by 
$\dd'_x,\dd_u$ the partial derivatives in
the coordinates $x,u$; then $\dd_t=\dd_u$, $\dd_x=\dd'_x-\dd_u$, and
$x^{k+1}\dd_x+t^{k+1}\dd_t=x^{k+1}\dd'_x+(t^{k+1}-x^{k+1})\dd_u$.
Therefore
\[
-(k+1)!\,\widetilde{\cD}_k(x^bu^c)=
(k+1)(t^k-x^k)\,x^bu^c+b\,x^{b+k}u^c+c\,(t^{k+1}-x^{k+1})\,x^bu^{c-1},
\]
where the last summand is $0$ for $c=0$. Now \eqref{equ.action} follows
by expanding $t^k=(x+u)^k$ and $t^{k+1}=(x+u)^{k+1}$ with the binomial
formula, and using $(k+1)\binom{k}{j}=(j+1)\binom{k+1}{j+1}$.

By iterating \eqref{equ.action}, starting with $(b,c)=(0,a)$, the images of $u^a$ under the words occurring in
\eqref{equ.threeequalities1} are given by the following tables, where each row contains the
coefficients of the indicated monomial.

\[
\renewcommand{\arraystretch}{1.6}
\begin{array}{c|cc}
 & \widetilde{\cD}_2(u^a) & \widetilde{\cD}_1^2(u^a)\\ \hline
x^{2}u^{a} & - \frac{a}{2} & \frac{a (2 a + 1)}{2}\\
xu^{a+1} & - \frac{a + 2}{2} & \frac{(a + 2) (2 a + 1)}{2}\\
u^{a+2} & - \frac{a + 3}{6} & \frac{(a + 2) (a + 3)}{4}\\
\end{array}
\]
\smallskip
\[
\renewcommand{\arraystretch}{1.6}
\begin{array}{c|ccc}
 & \widetilde{\cD}_3(u^a) & \widetilde{\cD}_1\widetilde{\cD}_2(u^a) & \widetilde{\cD}_1^3(u^a)\\ \hline
x^{3}u^{a} & - \frac{a}{6} & \frac{a (a + 1)}{2} & - \frac{a (a + 1) (2 a + 1)}{2}\\
x^{2}u^{a+1} & - \frac{a + 2}{4} & \frac{3 (a + 1) (a + 2)}{4} & - \frac{3 (a + 1) (a + 2) (2 a + 1)}{4}\\
xu^{a+2} & - \frac{a + 3}{6} & \frac{5 (a + 2) (a + 3)}{12} & - \frac{3 (a + 1) (a + 2) (a + 3)}{4}\\
u^{a+3} & - \frac{a + 4}{24} & \frac{(a + 3) (a + 4)}{12} & - \frac{(a + 2) (a + 3) (a + 4)}{8}\\
\end{array}
\]
\smallskip
\[
\renewcommand{\arraystretch}{1.6}
\begin{array}{c|ccc}
 & \widetilde{\cD}_4(u^a) & \widetilde{\cD}_1\widetilde{\cD}_3(u^a) & \widetilde{\cD}_2^2(u^a)\\ \hline
x^{4}u^{a} & - \frac{a}{24} & \frac{a (2 a + 3)}{12} & \frac{a (3 a + 2)}{12}\\
x^{3}u^{a+1} & - \frac{a + 2}{12} & \frac{(a + 2) (2 a + 3)}{6} & \frac{(a + 2) (3 a + 2)}{6}\\
x^{2}u^{a+2} & - \frac{a + 3}{12} & \frac{(a + 3) (7 a + 16)}{24} & \frac{(a + 3) (5 a + 8)}{12}\\
xu^{a+3} & - \frac{a + 4}{24} & \frac{(a + 3) (a + 4)}{8} & \frac{(a + 4) (2 a + 5)}{12}\\
u^{a+4} & - \frac{a + 5}{120} & \frac{(a + 4) (a + 5)}{48} & \frac{(a + 3) (a + 5)}{36}\\
\end{array}
\]

\noindent Taking the combinations of the columns with coefficients $(2a+1,\,1)$,
$(3(a+1)(a+2),\,3(a+1),\,1)$ and $(2(a+4),\,2,\,-1)$, respectively, all rows vanish except the
last one, whose entries become $\frac{(a+3)(4-a)}{12}$, $-\frac{a+4}{4}$ and
$\frac{(6-a)(a+5)}{360}$. This proves \eqref{equ.threeequalities1} and concludes the proof of
Lemma~\ref{lem.gap}.

\begin{lemma}\label{lem.main3model}
Let $1\le n<m$ be integers. Then $\phi^m\in U(\mathfrak g)\phi^n$ if and only if
\[
n=1\qquad\text{or}\qquad m\ge n+2\ \text{ and }\ (n,m)\ne(5,7).
\]
\end{lemma}

\begin{proof}
We write $n\to m$ if 
$\phi^m\in U(\mathfrak g)\phi^n$. We consider separately the three cases: $m\ge n+2$ with $(n,m)\not=(5,7)$, $m=n+1$ and $(n,m)=(5,7)$.

1) \emph{$m\ge n+2$ and $(n,m)\not=(5,7)$}.
The coefficients on the right-hand sides of
\eqref{equ.gap2}, \eqref{equ.gap3} and \eqref{equ.gap4} vanish only for
$n=5$, never, and only for $n=7$, respectively. Hence $n\to n+3$ for
every $n$, $n\to n+2$ for every $n\ne5$, and $n\to n+4$ for every
$n\ne7$, while $7\to9\to11$. For gap five we have $n\to n+2\to n+5$ if
$n\ne5$, and $5\to8\to10$. If $d\ge6$, then $n\to n+d-3$ by induction on
$d$, and $n+d-3\to n+d$. Thus $n\to m$ whenever $m\ge n+2$ and
$(n,m)\ne(5,7)$.

2) \emph{$m=n+1$.} We have $\cD_1\phi^1=-\phi^2$,
so that $1\to2$; together with the previous step this gives $1\to m$
for every $m\ge2$, in accordance with Theorem~\ref{thm.main1}. Let now
$n\ge2$ and $a=n-1\ge1$. The homogeneous component of degree $n+1$ of
$U(\mathfrak g)\phi^n$ is the line spanned by $\cD_1\phi^n$, and by
\eqref{equ.action}
\[
\dd_t\cD_1\phi^n=\frac{1}{a!}\,\widetilde{\cD}_1(u^a)
=-\frac{1}{a!}\Bigl(a\,xu^a+\frac{a+2}{2}\,u^{a+1}\Bigr),
\]
which is not a multiple of $\dd_t\phi^{n+1}=u^{a+1}/(a+1)!$. Since
$\dd_t$ is injective, $\phi^{n+1}\notin U(\mathfrak g)\phi^n$.

3) \emph{$(n,m)=(5,7)$.} Since $(9\cD_2+\cD_1^2)\phi^5=0$, 
the homogeneous component of degree $7$ of
$U(\mathfrak g)\phi^5$ is spanned by $\cD_2\phi^5$. Since 
\[\widetilde{\cD}_2(u^4)=-\frac{12x^{2}u^4+18xu^5+7u^6}{6}\]
by \eqref{equ.action}, the image under $\dd_t$ of this component is a line which does
not contain $\dd_t\phi^7=u^6/6!$, and $\phi^7\notin U(\mathfrak g)\phi^5$.
\end{proof}

According to Lemmas~\ref{lem.pippo} and \ref{lem.injective}, Theorem~\ref{thm.main3} follows immediately from Lemma~\ref{lem.main3model}.

\section{Algebraic interpretations}
\label{sec.interpretations}

\subsection{The hierarchy and the Nijenhuis--Richardson bracket}

The Nijenhuis--Richardson bracket makes it possible to regard the whole
hierarchy as a single operator
\[
\Phi_f=\sum_{r\ge1}\Phi_f^r\in \NR(A).
\]
Its relation with homotopy Lie algebras is classical: see
\cite[Prop. 2]{kravchenko2000} and
\cite[Sec. 1.4 and Thm. 2.1]{markl2}. We recall the construction in
our symmetric graded convention, including the reason that all higher
Jacobi identities follow from one square-zero operator. The same
coalgebra description for unit-annihilating operators on unital algebras
is given in \cite[Sec. 1.2, Def. 1.18 and Lem. 1.20]{bandiera}.

Let $S^c(A)=\bigoplus_{r\ge1}A^{\odot r}$ be the reduced symmetric
coalgebra. Its coproduct is the sum over shuffles with two nonempty
blocks, with their Koszul signs. An element $h\in \NR(A)$ has a unique
extension to a coderivation $\widehat h$ of $S^c(A)$, explicitly
\[
\widehat h(a_1\odot\cdots\odot a_N)=
\sum_{r=1}^N\sum_{\sigma\in S(r,N-r)}\epsilon(\sigma)
h_r(a_{\sigma(1)},\ldots,a_{\sigma(r)})
\odot a_{\sigma(r+1)}\odot\cdots\odot a_{\sigma(N)},
\]
where $h_r$ denotes the component of arity $r$. Projection of the
commutator of two such coderivations onto $A$ gives exactly the
Nijenhuis--Richardson bracket of Section~\ref{sec.NR}. All sums on an
input of fixed symmetric degree are finite.

Denote by $E$ the coalgebra automorphism whose component
$A^{\odot r}\to A$ is the product $\mu_{r-1}$ for every $r\ge1$.
More explicitly, $E$ sums over set partitions of the inputs, multiplies
the elements in each block, and takes the symmetric product of the
resulting block products, with the Koszul sign. Its component preserving
symmetric degree is the identity, so it is invertible. The components
of its inverse are
\[
(E^{-1})_r=(-1)^{r-1}(r-1)!\,\mu_{r-1}.
\]
Indeed, composition of these coalgebra maps is substitution of their
exponential generating series; the two series are
$e^z-1$ and $\log(1+z)$. This is the coalgebra form of the change of
coordinates in \cite[Thm. 2.1]{markl2}.

\begin{proposition}\label{prop.conjugation}
For every homogeneous linear operator $f\colon A\to A$,
\[
\widehat{\Phi_f}=E^{-1}\widehat f E.
\]
Consequently, for homogeneous $f,g\colon A\to A$, we have
\[
[\Phi_f,\Phi_g]_{\NR}=\Phi_{[f,g]},\qquad
[f,g]=fg-(-1)^{|f||g|}gf.
\]
\end{proposition}

\begin{proof}
Fix a nonempty subset of $p$ inputs on which $f$ acts after their
multiplication, and put $r=N-p$. The remaining $r$ inputs are partitioned
into $k$ blocks by $E$. The projection of $E^{-1}$ multiplies these blocks
with the value of $f$ and contributes $(-1)^k k!$. Thus the coefficient
of this distinguished $p$-input term is
\[
\sum_{k=0}^r(-1)^k k!\stirl{r}{k}=(-1)^r,
\]
where $\stirl{r}{k}$ is the number of partitions of an $r$-element set
into $k$ nonempty blocks, including $\stirl{0}{0}=1$.
For completeness, its exponential generating series is
\[
\sum_{r\ge0}\left(\sum_{k=0}^r(-1)^k k!\stirl{r}{k}\right)
\frac{z^r}{r!}
=\sum_{k\ge0}(-1)^k(e^z-1)^k=e^{-z}.
\]
The Koszul signs compose to the sign of moving the distinguished inputs
to the front. Indeed, let the distinguished block have parity $d$ and
the preceding blocks total parity $s$. Applying $f$ contributes
$(-1)^{|f|s}$, and moving its output to the front contributes
$(-1)^{(|f|+d)s}$. Their product is $(-1)^{ds}$, the sign of moving
the original block to the front. This applies to both parities of $f$;
the multiplication maps are even. We obtain exactly
\eqref{equ.defiKoszul}. Coderivations
are determined by their projections onto $A$, proving the first identity.
Conjugation preserves graded commutators, and
$[\widehat f,\widehat g]=\widehat{[f,g]}$, proving the second.
\end{proof}

\begin{remark} Proposition~\ref{prop.conjugation} is essentially equivalent to \cite[Thm. 2.1]{MR}, where it is proved that 
\[
\Phi_f=\exp\left(-\sum_{n=1}^{\infty}K_n\rho_n\right)f,\]
where $K_n$ is the sequence of rational numbers defined by the recursive equations
\[ K_1=1,\qquad K_n=\frac{-2}{(n+2)(n-1)}\sum_{i=1}^{n-1} \stirl{n+1}{i}K_i.\]
\end{remark}

In particular, if $\delta$ has degree $1$  and $\delta^2=0$, then
$\widehat{\Phi_\delta}^{\,2}=0$. Equivalently, for every $N\ge1$,
\[
\sum_{i+j=N+1}\Phi_\delta^i\wedgebar\Phi_\delta^j=0.
\]
These are precisely the higher Jacobi identities for a homotopy Lie
algebra in the symmetric convention. In the present graded setting this
means a $\Z$-graded $L_\infty$-algebra in the shifted convention; for
a $\Z$-graded algebra and $\delta$ of degree $1$ it is the usual
degree-$1$ symmetric convention of \cite[Sec. 1.4]{markl2}.
The coalgebra automorphism $E$ identifies this structure with the
unary one $(A,\delta)$.

If $A$ is unital and $\delta(1)=0$, differential order gives a second
interpretation. Koszul's normalized brackets include the empty-input
term $(-1)^r\delta(1)a_1\cdots a_r$; hence they agree with ours under
this assumption \cite[Sec. 1]{koszul85}.
An operator of order at most $s$ therefore has
$\Phi_\delta^r=0$ for $r>s$. In particular, a square-zero operator $\delta$ of degree $1$ and of order at most two with $\delta(1)=0$ is a BV operator. Its binary
operation, with the usual change of sign
$\{a,b\}=(-1)^{|a|}\Phi_\delta^2(a,b)$, is the odd Poisson bracket
of a BV algebra \cite[Sec. 2, Lem. 1]{kravchenko2000}.
The arity-three part of the square-zero identity gives its Jacobi
identity, and \eqref{equ.defiakman} with $\Phi_\delta^3=0$ gives its
Leibniz rule. Operators of higher order give the higher homotopies.
Theorems~\ref{thm.main1} and \ref{thm.main2} express these same
operations through iterated Nijenhuis--Richardson commutators with
multiplication; their hypotheses do not require that $f$ be odd or
square-zero.

\subsection{Universal ordered bases}

The word ``basis'' must be understood universally. For a particular
$A$ and $f$ the operators may be dependent, or may all vanish. Let
$\mathcal U_n$ be the vector space of universal operations spanned by
\[
f\longmapsto\rho_{i_1}\cdots\rho_{i_s}(f),\qquad
i_1+\cdots+i_s=n,\quad i_j\ge1,
\]
where equality means equality for every graded commutative algebra and
every linear $f$. We give a determinant proof of the basis property
in \cite[Thm. 2.3]{MR}, and at the same time obtain the reversed basis.

\begin{proposition}\label{prop.bases}
In the notation above, for every $n\ge1$, the space $\mathcal U_n$ has dimension $n$.
Both families
\[
\bigl((2\rho_1)^{n-i}\rho_i\bigr)_{i=1}^n,
\qquad
\bigl(\rho_i(2\rho_1)^{n-i}\bigr)_{i=1}^n
\]
are bases of $\mathcal U_n$.
\end{proposition}

\begin{proof}
In the polynomial representation put
\[
v_i=(2\cD_1)^{n-i}\cD_i(t),\qquad
w_i=\cD_i(2\cD_1)^{n-i}(t).
\]
All polynomials generated from $t$ by words of positive weight $n$ lie in
\[
W_n=\left\{G\in\Q[x,t]_{n+1}\;\middle|\;t\mid G,\quad
\left.\partial_tG\right|_{t=x}=0\right\},
\]
where the subscript denotes total degree. To see the constraint, observe
that for every polynomial $G$,
\[
\left.\partial_t(\cD_kG)\right|_{t=x}
=-\frac{x^{k+1}}{(k+1)!}\frac{d}{dx}
\left(\left.\partial_tG\right|_{t=x}\right).
\]
For $G=t$ the expression being differentiated is $1$, so the first
positive-weight action gives zero and subsequent actions preserve zero.
The space $(t\Q[x,t])_{n+1}$ has dimension $n+1$, and the displayed
constraint is one nonzero scalar condition, so $\dim W_n=n$.

Assume $n\ge2$. We compute the coefficient matrix of the $v_i$ in the
$n$ rows $x^dt^{n+1-d}$ with $d=0,1,3,\ldots,n$.
The first two columns have $x$-degree at most two, since
$(2x-x^2\partial_x)(x^2)=0$. Their first two entries are
\[
\begin{array}{c|cc}
&v_1&v_2\\ \hline
t^{n+1}&(-1)^n n!/2&(-1)^{n-1}n!/12\\[2pt]
xt^n&-(-1)^n n!&-(-1)^{n-1}(n-1)!(n-2)/6
\end{array}
\]
and the determinant of this two-by-two block is
$-n!(n-1)!/6$.
Indeed $v_1=\frac12(2\cD_1)^n(t)$ gives its column from
\eqref{equ.paperina}; for $v_2$ use
\[
\cD_2(t)=x^2t/2-t^3/6,
\qquad
e^{2\cD_1}\cD_2(t)
=\frac{x^2t}{2(1+t)}-
\frac{(1+x)^2t^3}{6(1+t)^3},
\]
and extract degree $n+1$ with multiplier $(n-2)!$.
For $i\ge3$, the branch beginning at $-t^{i+1}/(i+1)!$ has
$x$-degree at most two. The branch beginning at $x^it/i!$ never
decreases $x$-degree. Thus the entries with $3\le d<i$ vanish and the
entry with $d=i$ is
\[
\frac{(-1)^{n-i}(n-i)!}{i!}.
\]
This last coefficient follows by using only $-t^2\partial_t$ in the
$n-i$ applications of $2\cD_1$. The chosen matrix is block triangular,
with determinant
\[
-\frac{n!(n-1)!}{6}
\prod_{i=3}^n\frac{(-1)^{n-i}(n-i)!}{i!}\ne0.
\]
For $n=2$ the product is empty. For $n=1$ the single vector
$\cD_1(t)=xt-t^2/2$ is nonzero. Consequently the $v_i$ form a basis
of $W_n$ for every $n\ge1$.

The bracket relation
$[2\cD_1,\cD_j]=(1-j)(j+2)\cD_{j+1}$ gives
\[
v_i=\sum_{k=0}^{n-i}\binom{n-i}{k}
\left(\prod_{s=0}^{k-1}(1-i-s)(i+s+2)\right)w_{i+k}.
\]
This follows by induction from
$X^mY=\sum_{k=0}^m\binom{m}{k}(\operatorname{ad}X)^k(Y)X^{m-k}$.
The change of basis is triangular with diagonal entries one, so the
$w_i$ are also a basis of $W_n$.

Finally, by Lemma~\ref{lem.injective}, the polynomial model detects universal equalities. 
\end{proof}

\subsection{Unit-annihilating operators}

For a particular algebra and a particular operator, $\Phi^m_f$ may
belong to the $L(A)$-submodule generated by $\Phi^n_f$ also when the pair $(n,m)$ does
not satisfy the criterion of Theorem~\ref{thm.main3}, for instance when
$\Phi^m_f=0$. For unital algebras and operators annihilating the unit
this is the only possibility.

\begin{lemma}\label{lem.unit}
Let $A$ be a graded commutative algebra with unit $1\in A^0$.
\begin{enumerate}
\item If $f\colon A\to A$ is a linear operator with $f(1)=0$, then for
every $r\ge1$ the antibracket $\Phi^r_f$ vanishes whenever one of its
arguments is $1$.
\item Let $F\in \NR_{r-1}(A)$ be an operator of arity $r$ which vanishes
whenever one of its arguments is $1$. Then, for every $k\ge1$,
\[
(\rho_kF)(a_1,\ldots,a_r,\underbrace{1,\ldots,1}_{k})
=(1-r)F(a_1,\ldots,a_r).
\]
\end{enumerate}
\end{lemma}

\begin{proof}
By graded symmetry, and since $1$ is even, in the first item we may
assume that the unit is the last argument. For $r=1$ the claim is the
hypothesis $f(1)=0$, while for $r\ge1$ the recursive formula
\eqref{equ.defiakman} with $c=1$ gives
\[
\Phi^{r+1}_f(a_1,\ldots,a_{r-1},b,1)=-\Phi^r_f(a_1,\ldots,a_{r-1},1)\,b,
\]
and the first item follows by induction on $r$.

For the second item write
$\rho_kF=[\mu_k,F]_{\NR}=\mu_k\wedgebar F-F\wedgebar\mu_k$, since
$\mu_k$ has degree $0$, and evaluate on $(a_1,\ldots,a_r,1,\ldots,1)$.
In $\mu_k\wedgebar F$ the only nonvanishing summand is the one where
$F$ receives $a_1,\ldots,a_r$, and it gives $F(a_1,\ldots,a_r)$. In
$F\wedgebar\mu_k$ the $r-1$ arguments of $F$ outside $\mu_k$ must be
different from $1$, so $\mu_k$ receives the $k$ units and exactly one
$a_i$: this gives $r$ summands, each equal to $F(a_1,\ldots,a_r)$,
because the Koszul sign of the shuffle moving $a_i$ to the front is
compensated by the graded symmetry of $F$.
\end{proof}

\begin{proposition}\label{prop.unital}
Let $A$ be a graded commutative algebra with unit $1\in A^0$, let
$f\colon A\to A$ be a linear operator with $f(1)=0$, and let $1\le n<m$
be integers not satisfying the criterion of Theorem~\ref{thm.main3},
namely $m=n+1\ge3$ or $(n,m)=(5,7)$. Then
\[
\Phi^m_f\in U(L(A))\Phi^n_f\iff \Phi^m_f=0,
\]
that is, if and only if $f$ is a differential operator of order at most
$m-1$.
\end{proposition}

\begin{proof}
Let $d=m-n\in\{1,2\}$. The component of arity $m$ of $U(L(A))\Phi^n_f$ is
spanned by $\rho_1\Phi^n_f$ if $d=1$, and by $\rho_1^2\Phi^5_f$ and
$\rho_2\Phi^5_f$ if $d=2$; by \eqref{equ.caso5-7} it is spanned by
$\rho_d\Phi^n_f$ in both cases. Hence $\Phi^m_f\in U(L(A))\Phi^n_f$ if and
only if $\Phi^m_f=\lambda\rho_d\Phi^n_f$ for some scalar $\lambda$.
Evaluating such an equality on $(a_1,\ldots,a_n,1,\ldots,1)$, with $d$
units, Lemma~\ref{lem.unit} gives
\[
0=\lambda(1-n)\Phi^n_f(a_1,\ldots,a_n)
\]
for all $a_1,\ldots,a_n\in A$. Since $n\ge2$, we get $\lambda\Phi^n_f=0$
and then $\Phi^m_f=\rho_d(\lambda\Phi^n_f)=0$. The converse is clear.
\end{proof}

\begin{example} We can use Lemma~\ref{lem.unit}
 for a different proof of the ``only if'' part of Theorem~\ref{thm.main3}.
Take $A=\K[z]$ and $f\colon A\to A$, $f(p(z))=p(0)-p(z)$.
Then $f(1)=0$ and the binomial sum in \eqref{equ.defiKoszul} gives 
$\Phi_f^m(z,\ldots,z)=(-1)^m z^m$. 

For $m=n+1\ge 3$ or  $(n,m)=(5,7)$ put $d=m-n$. By arity and \eqref{equ.caso5-7}, any expression of arity 
$m$ in $U(L(A))\Phi_f^n$ is a scalar multiple of $\rho_d \Phi_f^n$. By Lemma~\ref{lem.unit}
the operator $\Phi_f^m$  vanishes on $n$ copies of $z$ and $d$ units, while 
$\rho_d\Phi_f^n$ is equal to 
$(1-n)(-1)^n z^n$ on those inputs. So the scalar has to be zero, which contradicts the value on $m$ copies of $z$.
\end{example}

\subsection*{AI use.}
Haobo Ma and Wenlin Zhang used AI tools, namely ChatGPT Pro (GPT-6 Pro), Codex (gpt-6.1-sol) and Claude Opus 5.5 (via Claude Code), for literature search, computation and double-checking. Marco Manetti and Giulia Ricciardi used Claude Opus 5.5 for computation and double checking. All proofs can be checked by hand.
All the authors take full responsibility for their contributions.

\end{document}